\documentclass[11pt,reqno]{article}
\usepackage{latexsym, amsmath, amssymb, amsthm, a4, epsfig}
\usepackage{graphicx}
\usepackage{color}

\usepackage[colorlinks=true,linkcolor=blue,citecolor=blue,linktoc=all]{hyperref}

\newtheorem{theorem}{Theorem}[section]

\newtheorem{lemma}[theorem]{Lemma}
\newtheorem{prop}[theorem]{Proposition}

\newtheorem{remark}{Remark}

\newcommand{\nm}{\noalign{\smallskip}}
\newcommand{\ds}{\displaystyle}
\newcommand{\p}{\partial}

\newcommand{\diag}{\operatorname{diag}}

\newcommand{\Rbb}{\mathbb{R}}

\renewcommand{\div}{\mbox{div}\,}

\newcommand{\la}{\langle}
\newcommand{\ra}{\rangle}

\newcommand{\Jcal}{\mathcal{J}}

\newcommand{\Scal}{\mathcal{S}}

\newcommand{\Ga}{\alpha}
\newcommand{\Gb}{\beta}
\newcommand{\Gd}{\delta}
\newcommand{\Ge}{\epsilon}

\newcommand{\Gvf}{\varphi}
\newcommand{\Gg}{\gamma}
\newcommand{\Gc}{\chi}

\newcommand{\Gl}{\lambda}
\newcommand{\Gn}{\eta}

\newcommand{\Gr}{\rho}

\newcommand{\Gs}{\sigma}

\newcommand{\GD}{\Delta}

\newcommand{\GG}{\Gamma}

\newcommand{\GO}{\Omega}

\newcommand{\beq}{\begin{equation}}
\newcommand{\eeq}{\end{equation}}

\def\ol{\overline}

\newcommand{\dd}{\,d}

\numberwithin{equation}{section}
\numberwithin{figure}{section}

\begin{document}

\title{A Characterization of Confocal Ellipsoids by Newtonian Potentials and Neutral Inclusion Problem\thanks{\footnotesize This work was partially supported by KIAS Individual Grant No. HP089001 via the June E Huh Center for Mathematical Challenges at Korea Institute for Advanced Study and NRF (of S. Korea) grant RS-2026-25586688.}}

\author{
Yong-Gwan Ji\thanks{Corresponding author. June E Huh Center for Mathematical Challenges, Korea Institute for Advanced Study, Seoul 02455, S. Korea. Email: \texttt{ygji@kias.re.kr}.}
\and Hyeonbae Kang\thanks{Department of Mathematics, Inha University, Incheon 22212, S. Korea. Email: \texttt{hbkang@inha.ac.kr, hdlee@inha.ac.kr}.}
\and Hyundae Lee\footnotemark[3]
}

\date{}
\maketitle

\begin{abstract}
We prove that if the difference of normalized Newtonian potentials of two nested domains is constant on each connected component of the outside of the larger domain and a polynomial of degree at most two inside the smaller domain, then the domains are confocal ellipsoids.  As a consequence, we prove that the core-shell structure of confocal ellipsoids is the only structure with a connected shell which is neutral to all uniform fields.
\end{abstract}


\tableofcontents

\section{Introduction}

In dimension three, Dive \cite{Dive} and Nikliborc \cite{Nikliborc} proved the converse of classical Newton's shell theorem for homogeneous ellipsoids by proving that if the Newtonian potential of a bounded domain is quadratic inside the domain, then the domain is an ellipsoid.  We establish a corresponding characterization for two nested domains.  If their normalized Newtonian potentials agree outside the larger domain and their difference is quadratic in the smaller domain, then the domains are confocal ellipsoids.  This characterization of confocal ellipsoids holds in every dimension $d\ge2$.

Let $d\geq 2$ and let $\GG$ be the fundamental solution of the Laplacian, \textit{i.e.},
\begin{align}
\GG(x)=
\begin{cases}
\dfrac{1}{2\pi}\log|x|, & d=2,\\[2ex]
\dfrac{1}{(2-d)\omega_d}|x|^{2-d}, & d\geq 3.
\end{cases}
\end{align}
Here, $\omega_d$ denotes the surface area of the unit sphere in $\Rbb^d$.

For a bounded Lipschitz domain $D \subset \Rbb^d$, the Newtonian potential \(N_D\) and the normalized Newtonian potential \(\widehat{N}_D\) of $D$ are defined by
\begin{align}\label{eq:potential-definition}
N_D(x)=\int_D\Gamma(x-y) \dd y, \quad \widehat{N}_D(x) =\frac{1}{|D|} N_D(x),
\end{align}
where $|D|$ denotes the volume of $D$.

Newton's shell theorem states that if \(D\) is an ellipsoid centered at the origin, then \(N_{\lambda D\setminus D}\) is constant in \(D\) for every \(\lambda>1\), or equivalently, the Newtonian potential \(N_D\) is quadratic in \(D\) (see, for example, \cite{DiFratta, Lamb, MacMillan, MMRSV} and \eqref{eq:newtonian-potential}). Dive \cite{Dive} and Nikliborc \cite{Nikliborc} proved the converse in three dimensions by showing that if \(D\) is a bounded domain and \(N_D\) is quadratic in \(D\), then \(D\) is an ellipsoid. The converse was proved in two dimensions by H\"older \cite{Holder} and in arbitrary dimension $d\geq 2$ by DiBenedetto-Friedman \cite{DF} (see also \cite{Karp}). We emphasize in relation to this paper that a different proof based on the obstacle variational formulation was produced by Liu \cite{Liu}.  The characterization of ellipsoids in terms of the Newtonian potential was used in an essential way in resolving Eshelby's conjecture by Kang-Milton \cite{KM} and Liu \cite{Liu}, which states that if the fields inside the inclusion generated by uniform loadings at infinity are uniform inside the inclusion, then the inclusion must be of ellipsoidal shape. DiBenedetto-Friedman \cite{DF} applied this characterization to the problem of bubble growth in porous media.

The corresponding problem has also been studied for domains that need not be bounded. It was shown by Karp-Margulis \cite{KarpMargulis} that the generalized Newtonian potential of a Lipschitz domain $D$ is quadratic in $D$ if and only if $\Rbb^d \setminus \overline{D}$ is a null quadrature domain. Equivalently, $\overline{D}$ is the coincidence set of a global solution to the obstacle problem. A partial classification of such coincidence sets was obtained by Eberle-Shahgholian-Weiss \cite{ESW} for $d\geq 6$, and the complete classification was recently obtained by Eberle-Figalli-Weiss \cite{EFW} for $d\geq 2$. More precisely, they proved that $D$ is either a half-space, an ellipsoid, a paraboloid, or a cylinder with an ellipsoid or a paraboloid as its base.

We now consider two nested domains. Let $D, \ \GO$ be bounded Lipschitz domains in $\Rbb^d$ such that $\overline{D} \subset \GO$. If $D$ and $\GO$ are confocal ellipsoids, then it is well-known (see \eqref{eq:newtonian-potential}) that $\widehat{N}_\GO-\widehat{N}_D=0$ in $\Rbb^d \setminus \GO$ and is quadratic in $D$. We prove the converse in a slightly more general form.

\begin{theorem}\label{thm:main}
Let $D,\GO$ be bounded Lipschitz domains in $\Rbb^d$ $(d \ge 2)$ such that $\overline{D} \subset \GO$. If
\beq\label{eq:main-assumption}
 \widehat{N}_\GO-\widehat{N}_D \text{ is a polynomial of degree $\le 2$  in $D$}, \ \ \nabla(\widehat{N}_\GO-\widehat{N}_D)=0
\text{ in }\Rbb^d\setminus\overline\GO,
\eeq
then $D$ and $\GO$ are confocal ellipsoids.
\end{theorem}

The problem to characterize confocal ellipsoids in terms of the property \eqref{eq:main-assumption} was raised by Kang-Lee-Sakaguchi \cite{KLS} in relation to neutrally coated inclusions. Let $D$ and $\GO$ be bounded Lipschitz domains in $\Rbb^d$ such that $\overline{D} \subset \GO$. The domain $D$ is regarded as a core and $\GO \setminus \overline{D}$ as a shell (or a coat), so that the pair $(D,\GO)$ is the coated inclusion.
Let $\Gs$ denote the conductivity distribution of the medium including the coated inclusion $(D, \GO)$ given by
\beq\label{conductivity}
\Gs = \Gs_c \chi_D + \Gs_s \chi_{\GO \setminus D} + \Gs_m \chi_{\Rbb^d \setminus \GO},
\eeq
where $\chi$ is the characteristic function. Here we assume that $\Gs_c \neq \Gs_s$ are positive constants, and $\Gs_m$ is a positive-definite symmetric matrix. We consider the following problem:
\beq\label{transgeneral}
\begin{cases}
\nabla \cdot \Gs \nabla u = 0 \quad \mbox{in } \Rbb^d, \\
u(x)- a \cdot x = O(|x|^{1-d}) \quad \mbox{as } |x| \to \infty,
\end{cases}
\eeq
where $a$ is a constant vector. The term $u(x)- a \cdot x$ depicts the perturbation of the potential $a \cdot x$ due to insertion of the coated inclusion $(D,\GO)$. If the potential is not perturbed outside, namely,
\beq\label{eq:neutrality}
u(x)- a \cdot x \equiv 0 \quad\mbox{in } \Rbb^d \setminus \GO,
\eeq
the coated inclusion $(D, \GO)$ is said to be neutral to the uniform field $a$.

It is well known that if $D$ and $\GO$ are confocal ellipsoids, then $(D,\GO)$ is neutral to all uniform fields for a suitable choice of the conductivities $\Gs_c$, $\Gs_s$, and $\Gs_m$ (see, for example, \cite{Tartar,Zhikov,AF,Milton,JKLS}). The problem is the converse; if $(D, \GO)$ is neutral to all uniform fields, then $D$ and $\GO$ are confocal ellipsoids, in particular, they are concentric balls if $\Gs_m$ is isotropic.  In two-dimensions, the converse is proved by Milton-Serkov \cite{MS} when $\Gs_c=0$ or $\infty$, and by Kang-Lee \cite{KL} for general $\Gs_c$. The proof in \cite{MS} relies on the existence of a conformal map from an annulus onto the shell \(\GO\setminus\ol D\) and that in \cite{KL} on the existence of harmonic conjugates, which do not extend directly to higher dimensions. In three dimensions, it is proved in \cite{KLS} (see also \cite{JKLS}) that if $(D, \GO)$ is neutral to all uniform fields and $\Gs_m$ is isotropic, then $D$ and $\GO$ are concentric balls, under the assumption that $\Gs_c > \Gs_s$.

In this paper, we prove the following theorem whose proof heavily relies on Theorem \ref{thm:main}. In fact, we prove that if a coated inclusion is neutral to all uniform fields, then \eqref{eq:main-assumption} holds.

\begin{theorem}\label{thm:neutrality}
Let $D$ and $\GO$ be bounded Lipschitz domains in $\Rbb^d$ $(d \ge 2)$ such that $\overline{D} \subset \GO$ and $\GO \setminus \ol D$ is connected. If $(D, \GO)$ is neutral to all uniform fields, then $D$ and $\GO$ are confocal ellipsoids.
\end{theorem}

It is worth mentioning that neutrality can also be achieved without a coating by introducing imperfect bonding at the interface, as shown by Benveniste-Miloh \cite{BM}. In particular, an ellipsoidal inclusion $D$ can be made neutral to all uniform fields by a suitable choice of the conductivities and the imperfect bonding coefficient on $\p D$. Conversely, in the case of imperfect bonding of high-conductivity type, it is proved by Eom-Fukushima-Ji-Kang-Li-Sakaguchi \cite{EFJKLS} that, under suitable assumptions, such a neutral inclusion must be an ellipsoid for $d=2,3$.

There is yet another problem related to confocal ellipsoids. It is shown in \cite{KLS} that if $(D, \GO)$ is neutral to all uniform fields, then the following problem admits a solution.
\beq\label{free}
\left\{
\begin{array}{ll}
\ds \GD w= k \quad &\mbox{in } \GO \setminus \overline{D}, \\
\nm
\ds \nabla w = 0 \quad &\mbox{on } \p \GO , \\
\nm
\ds \nabla w(x)= Ax +b \quad &\mbox{on } \p D,
\end{array}
\right.
\eeq
where $k$ is a non-zero constant, $A$ is a symmetric matrix, and $b$ is a constant vector, under some assumptions which we do not specify here. We emphasize that \eqref{free} is an over-determined boundary value problem because $\nabla w$ is prescribed on the boundaries. Then the problem is to prove that if \eqref{free} admits a solution for some $k$, $A$, and $b$, then $D$ and $\GO$ are confocal ellipsoids, in particular, they are concentric balls if $A$ is isotropic.
The isotropic case is resolved in \cite{KLS}.

It is also proved in \cite{KLS} that if $\p D$ is connected and \eqref{free} admits a solution,
	then the property \eqref{eq:main-assumption} holds (it is proved for $d=3$, but the same argument works for $d \ge 2$).  Thus we obtain the following theorem as an immediate consequence of Theorem \ref{thm:main}.

\begin{theorem}
Let $D$ and $\GO$ be bounded Lipschitz domains in $\Rbb^d$ $(d \ge 2)$ such that $\overline{D} \subset \GO$ and $\p D$ is connected. If \eqref{free} admits a solution, then $D$ and $\GO$ are confocal ellipsoids.
\end{theorem}

We now outline the proof of Theorem \ref{thm:main}. Set
	\begin{align}
	\label{W} W:=|\GO|(\widehat{N}_\GO-\widehat{N}_D).
	\end{align}
By \eqref{eq:main-assumption}, there is a polynomial $Q$ of degree at most two on $\Rbb^d$ such that $W=Q$ in $D$. We show that \(Q\) is strictly concave with a positive maximum. We also show that \eqref{eq:main-assumption} forces nonexistence of bounded connected components of $\Rbb^d \setminus \overline{\GO}$, and hence
the second condition in \eqref{eq:main-assumption} is equivalent to $W=0$ in $\Rbb^d \setminus \overline{\GO}$.

We then consider the following obstacle problem (see \cite{Friedman, KinderlehrerStampacchia}):
choose $R>0$ such that $\overline\GO\subset B_R$ ($B_R$ is the ball of radius $R$ centered at $0$) and define the admissible class
\begin{equation}\label{eq:admissible}
 K_R:=\left\{v\in H_0^1(B_R)\,\mid \,v\ge \max\{0,Q\} \ \text{a.e.}\right\},
\end{equation}
where the subscript $0$ means that the trace on $\p B_R$ is $0$, and the functional
\begin{equation}\label{eq:functional}
 \Jcal_R(v):=\int_{B_R}\left(\frac12|\nabla v|^2+v\right)\dd x.
\end{equation}
Liu-James-Leo \cite{LJL} considered a similar obstacle problem in their construction of periodic \(E\)-inclusions (inside which the field is uniform). We show that \(W\) belongs to $K_R$ and is the unique minimizer of \(\mathcal J_R\) over \(K_R\). These results are established in Section \ref{sec:obs}.
	
In Section \ref{sec:ell}, we use Brouwer's fixed-point theorem to show that, for any such quadratic polynomial $Q$, there is a pair of confocal ellipsoids $E \subset E_\Gr$ such that
\beq\label{1001}
|E_\Gr| (\widehat{N}_{E_\Gr}-\widehat{N}_E)(x)=Q(x), \quad x \in E.
\eeq
The function $|E_\Gr| (\widehat{N}_{E_\Gr}-\widehat{N}_E)$ is also a minimizer of $\Jcal_R$. Since the minimizer is unique, we have
$$
|\GO| (\widehat{N}_\GO-\widehat{N}_D)(x)= |E_\Gr| (\widehat{N}_{E_\Gr}-\widehat{N}_E)(x),
$$
and, applying $\GD$ on both sides, we conclude $D=E$ and $\GO=E_\Gr$.

We prove Theorem \ref{thm:neutrality} in Section \ref{sec:neutrality} by showing that neutrality to all uniform fields implies \eqref{eq:main-assumption}.

\section{Newtonian potential of ellipsoids}\label{sec:ell}

Let \(c_1,\ldots,c_d>0\) and consider the confocal family
\begin{align}\label{eq:ell}
E_t=\left\{x\in\Rbb^d \,\middle|\,
\sum_{j=1}^d\frac{x_j^2}{c_j^2+t}<1\right\},
\qquad t\geq 0.
\end{align}
Write \(E=E_0\) and define, for $\Gr\geq 0$,
\begin{align}
g_E(\rho):=\prod_{j=1}^d(c_j^2+\rho),\quad
\varphi_{E,j}(\rho):=\int_\rho^\infty\frac{ds}{(c_j^2+s)\sqrt{g_E(s)}},
\quad j=1,\ldots,d.
\end{align}

For \(x\notin\overline E\), let \(t_E(x)>0\) be the unique parameter such that
\(x\in\p E_{t_E(x)}\), or equivalently,
\begin{align}
\sum_{j=1}^d\frac{x_j^2}{c_j^2+t_E(x)}=1.
\end{align}
Set \(t_E(x)=0\) for \(x\in\overline E\). For \(\Gr\geq 0\), define
\(t_{E_\Gr}\), \(g_{E_\Gr}\), and \(\varphi_{E_\Gr,j}\) in the same way,
with \(c_j^2\) replaced by \(c_j^2+\Gr\). Since \((E_\Gr)_s=E_{\Gr+s}\)
for \(s\geq 0\), we have
\beq\label{eq:confocal-t-exterior}
\begin{aligned}
t_{E_\Gr}(x)&=t_E(x)-\Gr, && x\in\Rbb^d\setminus E_\Gr,\\
t_{E_\Gr}(x)&=t_E(x)=0, && x\in E.
\end{aligned}
\eeq
Since \(g_{E_\Gr}(s)=g_E(s+\Gr)\), a change of variable in the definition of
\(\varphi_{E_\Gr,j}\) gives, for \(j=1,\ldots,d\),
\beq\label{eq:confocal-phi-exterior}
\begin{aligned}
\varphi_{E_\Gr,j}(t_{E_\Gr}(x))&=\varphi_{E,j}(t_E(x)), && x\in\Rbb^d\setminus E_\Gr,\\
\varphi_{E_\Gr,j}(0)&=\varphi_{E,j}(\Gr).
\end{aligned}
\eeq

For all \(x\in\Rbb^d\), the Newtonian potential of \(E\) is given by
(see \cite{DiFratta, Lamb, MacMillan, MMRSV})
\begin{align}
\label{eq:newtonian-potential} N_E(x)
=\frac{\sqrt{g_E(0)}}{4}
\begin{cases}
\ds
2\log\frac{\sum_{j=1}^2 \sqrt{c_j^2+t_E(x)}}{2}
-1+\sum_{j=1}^2 \varphi_{E,j}(t_E(x)) x_j^2, & d=2,\\[3ex]
\displaystyle
-\int_{t_E(x)}^\infty\frac{ds}{\sqrt{g_E(s)}}
+\sum_{j=1}^d \varphi_{E,j}(t_E(x)) x_j^2, & d\geq 3.
\end{cases}
\end{align}
From \eqref{eq:newtonian-potential}, one readily obtains the well-known fact that any pair of confocal ellipsoids satisfies \eqref{eq:main-assumption}. Indeed, \eqref{eq:newtonian-potential} shows that $N_E$ and $N_{E_\Gr}$ are quadratic polynomials in $E$ and $E_\Gr$, respectively. Since $E\subset E_\Gr$, it follows that $\widehat{N}_{E_\Gr}-\widehat{N}_E$ is a quadratic polynomial in $E$. Moreover, since \(|E_\Gr|/|E|=\sqrt{g_{E_\Gr}(0)/g_E(0)}\), it follows from \eqref{eq:confocal-t-exterior}, \eqref{eq:confocal-phi-exterior}, and \eqref{eq:newtonian-potential} that the normalized Newtonian potentials satisfy \(\widehat{N}_E(x)=\widehat{N}_{E_\Gr}(x)\) for \(x\in\Rbb^d\setminus E_\Gr\).

We prove the following attainability result for pairs of confocal ellipsoids.
\begin{prop}\label{prop:detell}
Let $\Gd$ be a positive constant and $B$ a positive-definite symmetric matrix. There is a pair of confocal ellipsoids $E \subset E_\Gr$ such that
\beq\label{eq:100}
|E_\Gr| (\widehat{N}_{E_\Gr}-\widehat{N}_E)(x) = \Gd - \frac{1}{2} x \cdot Bx, \quad x \in E.
\eeq
\end{prop}

To prove Proposition~\ref{prop:detell}, we first recall the following lemma (see, for example, \cite[Lemma~2.1]{JR}). For completeness, we provide a simple proof, which is also based on Brouwer's fixed-point theorem.

\begin{lemma}\label{lem:surjectivity} Let
	\begin{align}
	\GD = \left\{ x \in \Rbb^d  \; | \;  x_j  > 0, \;\; \sum_{j=1}^{d} x_j = 1\right\}.
	\end{align}
If $F = (F_1, \cdots, F_d) : \overline{\GD} \to \overline{\GD}$ is continuous and $x_j = 0$ implies $F_j(x) = 0$ for every $j$, then for any $y \in \GD$ there is $x \in \GD$ such that $F(x)=y$.
\end{lemma}

\begin{proof}
Let $y \in \GD$. Writing $x_+=\max\{x,0\}$, define
	$$
	G_j(x) :=  \frac{(x_j + y_j - F_j(x))_+}{\displaystyle \sum_{k=1}^d (x_k + y_k - F_k(x))_+}.
	$$
	Since
	$$
	\sum_{k=1}^d (x_k + y_k - F_k(x))_+ \geq \sum_{k=1}^d (x_k + y_k - F_k(x)) = \sum_{k=1}^d x_k + \sum_{k=1}^d y_k  - \sum_{k=1}^d F_k(x) = 1,
	$$
	the map $G := (G_1, \cdots, G_d): \overline{\GD} \to \overline{\GD}$ is continuous. Since $\overline{\GD}$ is a nonempty compact convex subset of $\Rbb^d$, Brouwer's fixed-point theorem
	yields a point $x \in \ol\Delta$ such that $G(x)=x$.
	
	Now, we prove that $x \in \GD$. If $x_j=0$ for some $j$, then $G_j(x)=0$. On the other hand, we have from the assumption that $F_j(x) = 0$  and hence $y_j = 0$ which is a contradiction. Thus $x_j >0$ for all $j$ and hence $G_j(x) = x_j >0$, in other words, $x_j+y_j-F_j(x)>0$ for all $j$. Thus,
	$$
	\sum_{k=1}^d (x_k + y_k - F_k(x))_+ = \sum_{k=1}^d (x_k + y_k - F_k(x)) = 1,
	$$
	and
	$$
	x_j = G_j(x) = x_j + y_j - F_j(x).
	$$
	So, $F(x) = y$. This completes the proof.
\end{proof}

We now prove Proposition \ref{prop:detell}.

\noindent \textit{Proof of Proposition \ref{prop:detell}.} After rotation if necessary, we may assume that
\begin{align}\label{eq:B}
B = (\Gg - 1) \operatorname{diag}(b_1, \ldots, b_d)
\end{align}
for some $b = (b_1, \ldots, b_d) \in \GD$ and $\Gg > 1$.

We look for $E$ of the form given in \eqref{eq:ell}. Put
\begin{align*}
V_{E,\rho} := |E_\Gr| (\widehat{N}_{E_\Gr}-\widehat{N}_E) = N_{E_\rho} - \frac{|E_\rho|}{|E|} N_E
\end{align*}
for ease of notation.

For $x \in E$, the formula \eqref{eq:newtonian-potential} gives
\begin{align}
\label{eq:c3-inner-potential} N_E(x)
= \frac{\sqrt{g_E(0)}}{4}
\begin{cases}
\ds 2\log\frac{c_1+c_2}{2}-1
+ \sum_{j=1}^2 \varphi_{E,j}(0)x_j^2, & d=2,\\[2ex]
\ds -\int_0^\infty \frac{ds}{\sqrt{g_E(s)}}
+ \sum_{j=1}^d \varphi_{E,j}(0)x_j^2, & d\geq 3.
\end{cases}
\end{align}
and
\begin{align}
\label{eq:c3-outer-potential} N_{E_\rho}(x)
= \frac{\sqrt{g_{E_\Gr}(0)}}{4}
\begin{cases}
\ds 2\log\frac{\sqrt{c_1^2+\rho}+\sqrt{c_2^2+\rho}}{2}-1
+ \sum_{j=1}^2 \varphi_{E_\rho,j}(0)x_j^2, & d=2,\\[2ex]
\ds -\int_0^\infty \frac{ds}{\sqrt{g_{E_\rho}(s)}}
+ \sum_{j=1}^d \varphi_{E_\rho,j}(0)x_j^2, & d\geq 3.
\end{cases}
\end{align}
Since $|E_\rho|/|E| = \sqrt{g_{E_\rho}(0)}/\sqrt{g_E(0)}$
and $g_{E_\rho}(s) = g_E(s+\rho)$, we have
\begin{align}
\label{eq:c3-pair-potential} V_{E,\rho}(x)
= \frac{\sqrt{g_E(\rho)}}{4}
\left[
\int_0^\rho \frac{ds}{\sqrt{g_E(s)}}
+ \sum_{j=1}^d
\bigl[\varphi_{E,j}(\rho)-\varphi_{E,j}(0)\bigr]x_j^2
\right],
\quad x \in E.
\end{align}
Note that \eqref{eq:c3-pair-potential} also holds for $d=2$. In fact, differentiating the logarithm gives
\begin{align}
\label{eq:c3-log-derivative} \frac{d}{ds}\left(2\log\bigl(\sqrt{c_1^2+s}+\sqrt{c_2^2+s}\bigr)\right)
=\frac{1}{\sqrt{c_1^2+s}\sqrt{c_2^2+s}}
=\frac{1}{\sqrt{g_E(s)}}.
\end{align}
Therefore, for $d=2$, we have from \eqref{eq:c3-inner-potential}, \eqref{eq:c3-outer-potential}, and \eqref{eq:c3-log-derivative} that
\begin{align}
V_{E,\rho}(0)
&=\frac{\sqrt{g_E(\rho)}}{4}
\left(2\log\frac{\sqrt{c_1^2+\rho}+\sqrt{c_2^2+\rho}}{c_1+c_2}\right)
=\frac{\sqrt{g_E(\rho)}}{4}\int_0^\rho\frac{ds}{\sqrt{g_E(s)}}
\end{align}
and hence \eqref{eq:c3-pair-potential} also holds for $d=2$.

We first match $B$ in \eqref{eq:100}, in other words, we find $\tilde{E}$ and $\tilde{E}_{\tilde{\Gr}}$ such that
\beq\label{120}
\p_j^2 V_{\tilde{E},\tilde{\Gr}}= -(\Gg-1) b_j, \quad\text{in }\tilde E,\quad j=1,\ldots,d.
\eeq
Observe that
\begin{align*}
\p_j^2 V_{\tilde{E},\tilde{\Gr}}(x)
= -\frac{1}{2}\int_0^{\tilde{\rho}}
\frac{1}{\tilde{c}_j^2+s}
\prod_{k=1}^d
\left(\frac{\tilde{c}_k^2+\tilde{\Gr}}{\tilde{c}_k^2+s}\right)^{1/2}\,ds.
\end{align*}
Let $\tilde{\Gr}=1$ and let
\beq\label{cj2}
\tilde{c}_j^2 = \frac{1}{\Gg^{2a_j} - 1}
\eeq
where $a_j >0$. Making a change of variable $s=1-t$, we see that
\beq\label{eq:c3-pair-hessian}
\p_j^2 V_{\tilde{E},\tilde{\Gr}}(x) = - \frac{\Gn_j(a)}{2}\int_{0}^{1} \frac{p(a,t)}{1-\Gn_j(a) t } dt =: -(\Gg - 1) K_j(a)
\eeq
where
\begin{align}
\Gn_j(a) := 1 - \Gg^{-2a_j}, \quad p(a, t) := \prod_{k=1}^{d}(1-\Gn_k(a) t)^{-1/2}.
\end{align}
So, solving \eqref{120} amounts to solving
\beq\label{130}
K_j(a) = b_j, \quad j=1, \ldots, d.
\eeq
We emphasize that $b \in \GD$.

Suppose that $a \in \GD$. Then, $p(a,1)=\prod \Gg^{a_k}=\Gg$. It follows that
\begin{align}
\sum_{k=1}^{d} K_k(a) = \frac{1}{\Gg - 1} \int_{0}^{1} \frac{\p}{\p s} p(a, s) ds = 1,
\end{align}
and hence $K: = (K_1, \ldots, K_d)$ maps $\GD$ into $\GD$. Moreover, $K$ is continuous on $\overline{\GD}$ since $1-\Gn_j(a)t \geq 1-\Gn_j(a) \geq \Gg^{-2}>0$. If $a_j = 0$ for some $j$, then $\Gn_j(a) = 0$ and hence $K_j(a) = 0$. Therefore, we infer from Lemma \ref{lem:surjectivity} that there exists $a \in \GD$ such that $K(a) = b$.

Then, we have from \eqref{eq:B}, \eqref{eq:c3-pair-potential}, and
\eqref{eq:c3-pair-hessian} that
$$
V_{\tilde E,\tilde\Gr}(x)
=\tilde\Gd-\frac12 x\cdot Bx,\quad x\in\tilde E,
$$
where
$$
\tilde\Gd
=V_{\tilde E,\tilde\Gr}(0)
=\frac{\sqrt{g_{\tilde E}(\tilde\Gr)}}{4}
\int_0^{\tilde\Gr}\frac{ds}{\sqrt{g_{\tilde E}(s)}}>0.
$$

With $\Gl=\sqrt{\Gd/\tilde\Gd}$ set $E=\Gl\tilde E$ and
$\Gr=\Gl^2$. Then $E_\Gr=\Gl\tilde E_{\tilde\Gr}$ and
\begin{align}
V_{E,\Gr}(x)
= \Gl^2 V_{\tilde E,\tilde\Gr}(x/\Gl), \quad x\in E,
\end{align}
and hence \eqref{eq:100} holds.
\qed

\section[Proof of Theorem \ref*{thm:main}]{Proof of Theorem \ref{thm:main}}\label{sec:obs}

If $\p D$ is Lipschitz, then Calder\'on--Zygmund estimates give $N_D \in W^{2,p}_{\mathrm{loc}}(\Rbb^d)$ for $1<p<\infty$ (see \cite{Stein}), and the Sobolev embedding theorem gives $N_D \in C_{\mathrm{loc}}^{1,\Ga}(\Rbb^d)$ for $0<\Ga<1$. Let $\Scal_{\p D}$ be the single layer potential, namely,
\beq\label{eq:single-layer}
 \Scal_{\p D}[\varphi](x)
 =\int_{\p D}\GG (x-y)\varphi(y)\dd S_y, \quad x \in \Rbb^d.
\eeq
We have, for $x \in \Rbb^d$,
$$
\p_j N_D(x) = \int_D \frac{\p}{\p x_j} \GG(x-y)\,dy =-\int_D \frac{\p}{\p y_j} \GG(x-y)\,dy,
$$
and thanks to the divergence theorem
\beq\label{eq:2001}
\p_j N_D(x) =  -\Scal_{\p D}[\nu_{D,j}](x).
\eeq
Here $\nu_D=(\nu_{D,1}, \ldots, \nu_{D,d})$ is the outward unit normal to $\p D$.

The subscripts $+$ and $-$ denote non-tangential limits from the exterior and interior of $D$, respectively. Then $\nabla\Scal_{\p D}[\varphi] |_\pm \in L^2(\p D)$ and the following jump relation holds \cite{Verchota} (see also \cite{McLean}): For \(\varphi\in L^2(\partial D)\),
\beq\label{eq:singlejump}
 \nabla\Scal_{\p D}[\varphi] |_+
 -\nabla\Scal_{\p D}[\varphi]|_-
 =\varphi\nu_D
 \quad\text{a.e. on }\p D.
\eeq
It then follows from \eqref{eq:2001} that
\beq\label{eq:jump}
\p_i\p_j N_D|_+ - \p_i\p_j N_D|_- = -\nu_{D,i}\nu_{D,j} \quad\text{a.e. on }\p D.
\eeq

Recall the function $W$ defined by \eqref{W}. Setting $\Gg:=|\GO|/|D|$, we have
	\begin{align}
	W=N_\GO-\Gg N_D\in C_{\mathrm{loc}}^{1,\Ga}(\Rbb^d), \qquad 0<\Ga<1.
	\end{align}
Since $\chi_\GO-\Gg\chi_D$ has integral zero, $W(x)\to0$ as $|x|\to\infty$. Thus, by \eqref{eq:main-assumption}, $W$ has compact support and hence belongs to $C^{1,\Ga}(\Rbb^d)$.

We see from \eqref{eq:jump} that
\beq\label{eq:firstjump}
\p_i\p_j W|_+ - \p_i\p_j W|_- = \Gg \nu_{D,i}\nu_{D,j} \quad\text{a.e. on }\p D
\eeq
and
\beq\label{eq:secondjump}
\p_i\p_j W|_+ - \p_i\p_j W|_- = -\nu_{\GO,i}\nu_{\GO,j} \quad\text{a.e. on }\p \GO.
\eeq

Assume that $W$ in $D$ takes the form
\beq\label{eq:Q-general}
 W(x)=Q(x)=c + b\cdot x - \frac12 x \cdot B_Q x,
\eeq
where $c$ is a constant, $b$ a constant vector, and $B_Q$ a symmetric matrix.

\begin{lemma}\label{lem:hessian-negative}
The matrix $B_Q$ is positive-definite.
\end{lemma}

\begin{proof}
Fix $\xi\in\Rbb^d$ and write $\p_\xi=\xi\cdot\nabla$ (the directional derivative in the direction $\xi$). Put $u=\p_\xi W$. Then, $u\in H^1(\Rbb^d)$ and has compact support. So we have
$$
\int_{\Rbb^d}|\nabla u|^2\dd x =-\la \GD u,u\ra,
$$
where the right-hand side is the $H^{-1}-H^1$ duality pair.
Note that
$$
\GD u = \p_\xi \GD W= \p_\xi (\chi_\GO-\gamma\chi_D)
$$
in the sense of distribution. Thus we have
\begin{align}
 \int_{\Rbb^d}|\nabla u|^2\dd x
 =-\langle\p_\xi(\chi_\GO-\gamma\chi_D),u\rangle
 =\int_{\Rbb^d}(\chi_\GO-\gamma\chi_D)\p_{\xi}^2W\dd x.
 \label{eq:directional-energy}
\end{align}
Because $\nabla W=0$ in $\Rbb^d\setminus\GO$,
\[
 \int_\GO\p_{\xi}^2 W \dd x
 =\int_{\Rbb^d}\p_{\xi}^2 W \dd x=0.
\]
Since $\nabla^2 W=-B_Q$ in $D$, \eqref{eq:directional-energy} becomes
\begin{equation}\label{eq:hessian-energy}
 \int_{\Rbb^d}|\nabla\p_\xi W|^2\dd x
 =\Gg |D|\,\xi\cdot B_Q\xi.
\end{equation}
Thus $B_Q \ge 0$.

If $\xi\cdot B_Q \xi=0$ for a nonzero $\xi$, \eqref{eq:hessian-energy} implies that $\p_\xi W$ is constant. Since $\p_\xi W$ has compact support, $\p_\xi W=0$. Thus $W$ is constant on every line parallel to $\xi$.  Since $W$ has compact support, these constants must be $0$, and hence $W=0$. This is not possible since
\beq\label{eq:Delta-W}
\GD W= \chi_\GO - \Gg \chi_D.
\eeq
Hence $B_Q>0$.
\end{proof}

Since $B_Q$ is positive-definite, we may assume, after translation if necessary, that $Q$ in \eqref{eq:Q-general} is of the form
\beq\label{eq:Q-centered}
 Q(x)=\Gd_Q -\frac12 x\cdot B_Q x.
\eeq

\begin{lemma}\label{zero}
There is no bounded connected component of $\Rbb^d \setminus \ol{\GO}$ and $W=0$ in $\Rbb^d \setminus \ol{\GO}$.
\end{lemma}

\begin{proof}
Put
$$
V(x):=x\cdot\nabla W(x) .
$$	
Then, we have from the commutator identity $\GD (x \cdot \nabla) - x \cdot \nabla \GD = 2 \GD$ that $\GD V=2$ in $\GO\setminus\ol D$. We also have $V(x)= -x \cdot B_Q x \leq 0$ in $D$, and $V=0$ in $\Rbb^d\setminus\ol\GO$. By the maximum principle, $V\le 0$ in $\GO\setminus\ol D$, and hence in $\Rbb^d$.

For each $x\in\Rbb^d$ and $\Gl>0$,
$$
\frac{d}{d\Gl}W(\Gl x)=\Gl^{-1}V(\Gl x)\le 0,
$$
and hence
\beq\label{eq:radial}
W(\Gl x)\le W(x) \qquad (x\in\Rbb^d,\ \Gl \ge1).
\eeq

Suppose that $\Rbb^d\setminus\ol\GO$ has a bounded connected component $O$.
Choose nonzero $x\in O$ and $\Gl>1$ so that $p:=\Gl x\in\p O \subset \p\GO$.
Let $c$ denote the constant value of $W$ on $\ol O$, so that $W(p)=c$.
Since $x \in O$, $\Gl O$ is an open neighborhood of $p$. Every point of $\Gl O$ has the form $\Gl y$ for some $y\in O$, and \eqref{eq:radial} gives
	\begin{align}
	W(\Gl y)\le W(y)=c=W(p).
	\end{align}
Choose $\Ge >0$ so that $B_\Ge(p) \subset \Gl O$ and $B_\Ge(p) \cap D = \emptyset$. Since $\GD W=\Gc_\GO\ge0$ in $B_\Ge(p)$ and $W(p)= \max_{x \in B_\Ge(p)} W(x)$, the strong maximum principle implies that $W$ is constant in $B_\Ge(p)$.
But, this is impossible because $B_\Ge(p) \cap \GO \neq \emptyset$ and $\GD W=1$ there. So there is no bounded connected component in $\Rbb^d\setminus\ol\GO$.

Since $W$ has compact support and is constant in $\Rbb^d\setminus\ol\GO$, it vanishes there.
\end{proof}

\begin{lemma}\label{lem:W:condition}
The following statements hold:
\begin{itemize}
	\item[\textup{(i)}] $W(x) \ge Q(x), \quad x \in \Rbb^d.$
	\item[\textup{(ii)}] $W\ge0\quad\text{in }\Rbb^d$.
	\item[\textup{(iii)}] $\Gd_Q >0$
\end{itemize}
\end{lemma}

\begin{proof}
Recall that
$$
W(x)= N_\GO(x) - \Gg N_D(x).
$$
Let $\xi \neq 0$. By the jump relation \eqref{eq:firstjump}, we have
\beq
\p_{\xi}^2 W|_+ -\p_{\xi}^2 W|_- = \Gg (\xi \cdot \nu_{D})^2 \quad\text{a.e. on }\p D
\eeq
and by \eqref{eq:secondjump}
\beq
\p_{\xi}^2 W|_+ -\p_{\xi}^2 W|_- = -(\xi \cdot \nu_{\GO})^2 \quad\text{a.e. on }\p \GO.
\eeq
Since $W=Q$ in $D$, we have $\p_{\xi}^2 W|_- = -\xi \cdot B_Q \xi$ on $\p D$, and hence
\beq
\p_{\xi}^2 W|_+ = -\xi \cdot B_Q \xi + \Gg (\xi \cdot \nu_{D})^2 \quad\text{a.e. on }\p D.
\eeq
Since $W=0$ in $\Rbb^d \setminus \GO$, we have $\p_{\xi}^2 W|_+ =0$ on $\p\GO$, and hence
\beq
\p_{\xi}^2 W|_- = (\xi \cdot \nu_{\GO})^2 \quad\text{a.e. on }\p \GO.
\eeq

Let
\begin{equation}\label{eq:def-H}
 H=W-Q.
\end{equation}
Since $B_Q$ is positive-definite, we have
$$
\p_{\xi}^2 H|_+ = \Gg (\xi \cdot \nu_{D})^2 \geq 0 \quad\text{a.e. on }\p D,
$$
and
\beq
\p_{\xi}^2 H|_- = \xi \cdot B_Q \xi + (\xi \cdot \nu_{\GO})^2>0 \quad\text{a.e. on }\p \GO.
\eeq

Moreover, $\GD \p_{\xi}^2 H=\p_{\xi}^2 \GD H=0$ in $\GO \setminus \overline{D}$. By the maximum principle,
$\p_{\xi}^2 H \geq 0$ in $\GO \setminus \overline{D}$. Since $\p_{\xi}^2 H=0$ in $D$ and $\p_{\xi}^2 H=\xi \cdot B_Q \xi$ in $\Rbb^d \setminus \overline{\GO}$, $\p_\xi^2 H \ge 0$ in $\Rbb^d \setminus (\p D \cup \p\GO)$. Since $\xi$ is arbitrary, $\nabla^2 H \ge 0$ in $\Rbb^d \setminus (\p D \cup \p\GO)$. Since $H$ is $C^1(\Rbb^d)$, we conclude that $H$ is convex. Therefore, for all $y \in D$,
\begin{align}
H(x) \geq H(y) + \nabla H(y) \cdot (x-y) = 0,
\end{align}
and hence $W(x) \geq Q(x)$ in $\Rbb^d$.

Letting $\Gl \to \infty$ in \eqref{eq:radial}, we obtain $W(x) \geq 0$ for all $x \in \Rbb^d \setminus \{0\}$, and hence for all $x\in \Rbb^d$ by continuity. Therefore, we have from the positivity of $B_Q$, that $\Gd_Q = W(x) + \frac{1}{2} x \cdot B_Q x > 0$ for all nonzero $x \in D$.
\end{proof}

Lemma \ref{lem:W:condition} implies
\beq\label{eq:W-above-obstacle}
 W\ge\max\{0,Q\},
\eeq
and hence $W \in K_R$ defined by \eqref{eq:admissible}.

\begin{prop}\label{prop:obstacle-uniqueness}
The function $W$ is the unique minimizer of $\Jcal_R$ over $K_R$.
\end{prop}

\begin{proof}
Let $v \in K_R$. We have
\begin{align*}
\Jcal_R(v)-\Jcal_R(W) = \frac12\int_{B_R}|\nabla(v-W)|^2\dd x + \int_{B_R} \nabla(v-W) \cdot \nabla W \dd x + \int_{B_R} (v-W) \dd x.
\end{align*}
Since $v,W \in H^1_0(B_R)$, we have
$$
\int_{B_R} \nabla(v-W) \cdot \nabla W \dd x + \int_{B_R} (v-W) \dd x = \int_{B_R} (v-W) (1-\GD W) \dd x.
$$
Thanks to \eqref{eq:Delta-W}, we have
$$
1-\Delta W=\Gg\chi_D+\chi_{B_R\setminus\GO} .
$$
Since $W=Q$ in $D$ and $W=0$ in $B_R \setminus \GO$, we have
$$
\int_{B_R} \nabla(v-W) \cdot \nabla W \dd x + \int_{B_R} (v-W) \dd x = \Gg \int_{D} (v-Q) \dd x + \int_{B_R \setminus \GO} v \dd x.
$$
The right-hand side of the above identity is non-negative because $v \in K_R$. Thus, we have
\begin{equation}\label{eq:strict-convexity}
 \Jcal_R(v)-\Jcal_R(W)
 \ge\frac12\int_{B_R}|\nabla(v-W)|^2\dd x.
\end{equation}

If $\Jcal_R(v)=\Jcal_R(W)$, then \eqref{eq:strict-convexity} implies that $v-W$ is constant in $B_R$.  Since both $v$ and $W$ have zero trace on $\p B_R$, $v=W$.
\end{proof}

\noindent{\sl Proof of Theorem \ref{thm:main}-Completion}.
The quadratic $Q$ takes the form \eqref{eq:Q-centered} and $\Gd_Q >0$ by Lemma \ref{lem:W:condition}.
According to Proposition \ref{prop:detell}, there is a pair of confocal ellipsoids $E \subset E_\Gr$ such that
\beq\label{eq:ellipsoid-comparison}
W_e (x) := |E_\rho| (\widehat{N}_{E_\rho} - \widehat{N}_E)(x) = Q(x), \quad x \in E.
\eeq
Choose $R$ large enough so that $\overline{E}_\rho \cup \overline{\GO} \subset B_R$. Then both of $W$ and $W_e$ are minimizers of $\Jcal_R$ over $K_R$. Since the minimizer is unique, we have $W=W_e$. By applying $\GD$ on both sides, we have
$$
\chi_\GO - \frac{|\GO|}{|D|} \chi_D = \chi_{E_\rho} - \frac{|E_\rho|}{|E|} \chi_E \quad\text{on } \Rbb^d.
$$
So, $\GO = E_\rho$ and $D=E$. This completes the proof.
\qed

\section{Proof of Theorem \ref{thm:neutrality}}\label{sec:neutrality}

Suppose that $(D,\GO)$ is neutral to all uniform fields with respect to the conductivity distribution $\Gs$ given by \eqref{conductivity} with $\Gs_c \neq \Gs_s$. We show that the property \eqref{eq:main-assumption} is satisfied.

After rotation if necessary, we may
assume that
$$
\Gs_m=\diag (\Gs_{m,1},\ldots,\Gs_{m,d}).
$$
Let $u_j$ be the solution to \eqref{transgeneral} with $a=e_j$. By the neutrality condition \eqref{eq:neutrality}, $u_j=x_j$ in $\Rbb^d\setminus\ol\GO$. The following transmission conditions hold along $\p D$ and $\p\GO$:
\begin{align}
&u_j|_- =u_j|_+, \ \ \Gs_c \p_\nu u_j|_-= \Gs_s \p_\nu u_j|_+ \quad\text{on } \p D, \label{transD} \\
&u_j|_- =x_j, \ \ \Gs_s \p_\nu u_j|_-= \Gs_{m,j} \nu_j  \quad\text{on } \p \GO. \label{transGO}
\end{align}

We first prove that if $\Gs_c>\Gs_s$, then $\Gs_s I < \Gs_m$; if $\Gs_c<\Gs_s$, then $\Gs_s I> \Gs_{m}$. Since $\nabla \cdot \Gs \nabla u_j = 0$, the divergence theorem and the transmission condition \eqref{transGO} yield
\beq\label{5001}
	\int_{\GO}\p_j u_j\,dx = \int_{\p\GO} u_j \nu_j \,dS	=\int_{\p\GO}x_j\nu_j\,dS =|\GO|,
\eeq
and
\beq\label{5002}
\int_{\GO}\Gs|\nabla u_j|^2\,dx = \int_{\p\GO}\Gs_s \p_\nu u_j|_- u_j \,dS = \Gs_{m,j} \int_{\p\GO}\nu_j x_j \,dS = \Gs_{m,j}|\GO|.
\eeq
We apply \eqref{5001}, the Cauchy--Schwarz inequality, and \eqref{5002} consecutively to have
\begin{align*}
	|\GO|^2 &=\left(\int_{\GO}\p_j u_j\,dx\right)^2 \\
	&\le \left(\int_{\GO}\Gs^{-1}\,dx\right)
	\left(\int_{\GO}\Gs|\p_j u_j|^2\,dx\right) \\
&\le \left(\int_{\GO}\Gs^{-1}\,dx\right)
	\left(\int_{\GO}\Gs|\nabla u_j|^2\,dx\right) = \left(\int_{\GO}\Gs^{-1}\,dx\right) \Gs_{m,j}|\GO|.
\end{align*}
Since
$$
\int_{\GO}\Gs^{-1}\,dx = \frac{|D|}{\Gs_c}+\frac{|\GO|-|D|}{\Gs_s},
$$
we have
\beq\label{eq:conductivity-bounds1}
\left(\frac{\Gg^{-1}}{\Gs_c}+\frac{1-\Gg^{-1}}{\Gs_s}\right)^{-1} \le \Gs_{m,j}.
\eeq
On the other hand, since $x_j$ has the same boundary value as $u_j$ on $\p\GO$,
\eqref{5002} and the Dirichlet principle give
$$
\Gs_{m,j}|\GO|
	=\int_{\GO}\Gs|\nabla u_j|^2\,dx
	\le \int_{\GO}\Gs|\nabla x_j|^2\,dx
	=\Gs_c|D|+\Gs_s(|\GO|-|D|),
$$
and hence
\beq\label{eq:conductivity-bounds2}
\Gs_{m,j} \le \Gs_s+\frac{\Gs_c-\Gs_s}{\Gg}.
\eeq
If $\Gs_c>\Gs_s$, \eqref{eq:conductivity-bounds1} yields $\Gs_s<\Gs_{m,j}$ for all $j$, and hence $\Gs_s I<\Gs_m$. If $\Gs_c<\Gs_s$, \eqref{eq:conductivity-bounds2} yields $\Gs_s I>\Gs_m$.

Let $W$ be the function defined by \eqref{W}, that is,
$$
 W= |\GO| (\widehat{N}_\GO - \widehat{N}_D) = N_\GO - \Gg N_D,  \quad  \Gg=\frac{|\GO|}{|D|}.
$$
Our aim is to prove that $W$ is quadratic in $D$ and $\nabla W=0$ in $\Rbb^d\setminus\ol\GO$.
	
Set
\beq
\Ga:=\frac{\Gs_c}{\Gs_s}-1, \quad \Gb_j:=\frac{\Gs_{m,j}}{\Gs_s}-1, \ \ j=1, \ldots, d.
\eeq
Note that $\Gb_j \neq 0$. Let
\beq
v_j= \frac{1}{\Gb_j} u_j.
\eeq
Since $u_j=x_j$ in $\Rbb^d\setminus\ol\GO$, $\nabla v_j=e_j/\Gb_j$ there. Hence
$$
\frac{\Gs\nabla v_j}{\Gs_s} = \frac{\Gs_c}{\Gs_s} \chi_D \nabla v_j + \chi_{\GO \setminus D} \nabla v_j + \frac{\Gs_{m,j}}{\Gs_s} \chi_{\Rbb^d \setminus \GO} \nabla v_j =
\nabla v_j+\Ga\Gc_D\nabla v_j+\Gc_{\Rbb^d\setminus\ol\GO}e_j .
$$
	Since $\div(\Gs\nabla u_j)=0$, we obtain
	\begin{align}
	0 = \frac{1}{\sigma_s\beta_j}\div(\Gs\nabla u_j)=\operatorname{div}\!\left(\frac{\sigma\nabla v_j}{\sigma_s}\right)
	= \GD v_j + \Ga\operatorname{div}(\Gc_D\nabla v_j) + \p_j \chi_{\mathbb R^d\setminus\overline\Omega}
	\quad\text{in }\Rbb^d
	\end{align}
in the sense of distribution. Since $\chi_{\Rbb^d\setminus\ol\GO}=1-\chi_\GO$, we have
	\begin{align}
	\label{eq:transmission} \GD v_j=\p_j\Gc_{\GO}-\Ga\div(\Gc_D\nabla v_j)
	\quad\text{in }\Rbb^d.
	\end{align}
	
Choose $\Gvf\in C_c^\infty(\Rbb^d)$ such that $\Gvf=x_i$ on $\ol\GO$.
Since $v_j-x_j/\Gb_j = 0$ in $\Rbb^d \setminus \ol \GO$ and $\GD\Gvf=0$ in $\ol\GO$, we have
\begin{align}\label{eq:test-zero}
\langle\GD v_j,\Gvf\rangle = \langle\GD (v_j - x_j/\Gb_j),\Gvf\rangle
	&=\int_{\Rbb^d}(v_j-x_j/\Gb_j)\GD\Gvf\,dx=0.
\end{align}
On the other hand, we obtain
	\begin{align}
	\langle\p_j\Gc_{\GO},\Gvf\rangle -\Ga\langle\operatorname{div}(\Gc_D\nabla v_j),\Gvf\rangle
	&= -\int_{\GO}\p_j\Gvf\,dx+\Ga\int_D\nabla v_j\cdot\nabla\Gvf\,dx \nonumber \\
	&= -|\GO|\delta_{ij}+\Ga\int_D\p_i v_j\,dx. \label{600}
	\end{align}
Equating \eqref{eq:test-zero} and \eqref{600}, we have
$$
	\Ga\int_D\p_i v_j\,dx = |\GO|\delta_{ij},
$$
or equivalently
\beq\label{eq:mean}
\frac{1}{|D|}\int_D\nabla v_j\,dx=\frac{\Gg}{\Ga}e_j .
\eeq
	
Put
\begin{align}\label{eq:fields}
A_j=\Gc_D\left(\nabla v_j-\frac{\Gg}{\Ga}e_j\right),
	\quad G_j=v_j-\frac{x_j}{\Gb_j}-\p_j W .
\end{align}
We show that $A_j=0$ and $G_j=0$.

Since $\GD W=\Gc_{\GO}-\Gg\Gc_D$, it follows from
	\eqref{eq:transmission} that
\begin{align}
\GD G_j &=\GD v_j-\p_j(\Gc_{\GO}-\Gg\Gc_D) \nonumber \\
&= \p_j\Gc_{\GO}-\Ga\div(\Gc_D\nabla v_j) -\p_j(\Gc_{\GO}-\Gg\Gc_D)
	=-\Ga \,\div A_j . \label{eq:residual}
\end{align}
In particular, $G_j$ is harmonic in $\Rbb^d\setminus\ol D$, and so is
	$\div G$, where $G=(G_1,\ldots,G_d)$. Since $v_j=x_j/\Gb_j$ in $\Rbb^d\setminus\ol\GO$,
	$G=-\nabla W$, and hence $\div G=0$ there.
	Since $\ol D\subset\GO$, $\div G$ is harmonic
	across $\p\GO$. Since $\GO\setminus\ol D$ is connected, we obtain
	\begin{align}\label{eq:div_G_zero}
	\div G=0, \quad \text{ in } \Rbb^d\setminus\ol D.
	\end{align}
	
Since $\Gc_{\GO}-\Gg\Gc_D$ has integral zero, $W(x)\to 0$, $\nabla W(x)=O(|x|^{-d})$, and
	$\nabla^2 W(x)=O(|x|^{-d-1})$ as $|x|\to\infty$. Hence
	$\p_jW,G_j\in H^1(\Rbb^d)$. Moreover, $G+\nabla W = 0$ in $\Rbb^d\setminus\ol\GO$
	and $\int_{\Rbb^d}\GD W\,dx=|\GO|-\Gg|D|=0$. Thus
\begin{align}\label{eq:div-mean}
\int_D\operatorname{div}G\,dx
	=\int_{\Rbb^d}\operatorname{div}(G+\nabla W)\,dx
	-\int_{\Rbb^d}\GD W\,dx=0 .
\end{align}
Then, we have from \eqref{eq:fields}, \eqref{eq:residual}, \eqref{eq:div_G_zero}, and \eqref{eq:div-mean} that
\begin{align*}
	\Ga\sum_{j=1}^d\int_D A_j\cdot\nabla\p_j W\,dx
	&=\Ga\sum_{j=1}^d\int_{\Rbb^d} A_j\cdot\nabla\p_j W\,dx \\
	&=-\Ga\sum_{j=1}^d\int_{\Rbb^d} \left(\div A_j\right) \p_j W\,dx \\
	&=\sum_{j=1}^d\int_{\Rbb^d}\GD G_j \, \p_j W\,dx \\
&=-\sum_{j=1}^d\int_{\Rbb^d} \p_j G_j \,  \GD W\,dx \\
&= -\int_{\Rbb^d}(\div G)\GD W\,dx
	=(\Gg-1)\int_D\operatorname{div}G\,dx =0.
\end{align*}
Since $\Ga \neq 0$, we have
\beq\label{eq:hessian-orthogonality}
\sum_{j=1}^d\int_D A_j\cdot\nabla\p_j W\,dx  = 0.
\eeq

Since $\int_D A_j\,dx=0$ by \eqref{eq:mean}, it follows from \eqref{eq:fields} and \eqref{eq:hessian-orthogonality} that
	\begin{align}
	\label{eq:mixed} \begin{aligned}
	\sum_{j=1}^d\int_D A_j\cdot\nabla G_j\,dx
	&=\sum_{j=1}^d\int_D A_j\cdot
	\left(A_j + \left(\frac{\Gg}{\Ga} - \frac{1}{\Gb_j}\right)e_j - \nabla \p_j W\right)dx \\
	&=\sum_{j=1}^d\int_D |A_j|^2\,dx .
	\end{aligned}
	\end{align}
We have from \eqref{eq:residual} and \eqref{eq:mixed} that
	\begin{align}
	\label{eq:energy-identity} \begin{aligned}
	- \sum_{j=1}^d\int_{\Rbb^d} |\nabla G_j|^2 \dd x
	&= -\sum_{j=1}^d\int_{\Rbb^d} \Ga\, \div A_j \, G_j \dd x \\
	&= \sum_{j=1}^d\int_{\Rbb^d} \Ga A_j \cdot \nabla G_j \dd x = \Ga \sum_{j=1}^d\int_D |A_j|^2\,dx.
	\end{aligned}
	\end{align}
It then follows from \eqref{eq:mixed} and \eqref{eq:energy-identity} that
\begin{align*}
&\sum_{j=1}^d\int_{\Rbb^d}|\nabla G_j-A_j|^2\,dx
	+(1+\Ga)\sum_{j=1}^d\int_D|A_j|^2\,dx \\
&=\sum_{j=1}^d \int_{\mathbb R^d}|\nabla G_j|^2\,dx
	+ \Ga \sum_{j=1}^d \int_D|A_j|^2\,dx  =0.
\end{align*}
Since $1+\Ga=\Gs_c/\Gs_s>0$, $A_j=0$ and $\nabla G_j=0$ in $\Rbb^d$. Since $G_j\in L^2(\Rbb^d)$, $G_j=0$ in $\Rbb^d$.

Since
$$
\nabla\p_j W =\nabla \left(v_j-\frac{x_j}{\beta_j}\right)
	=\left(\frac{\Gg}{\Ga}-\frac{1}{\Gb_j}\right)e_j \quad \text{in } D,
$$
$\p_j W$ is affine in $D$ for each $j$ and hence $W$ is quadratic in $D$.
Since $v_j=x_j/\Gb_j$ in $\Rbb^d \setminus \ol{\GO}$, $G_j=0$ implies $\nabla W=0$ in $\Rbb^d\setminus\ol\GO$, that is, \eqref{eq:main-assumption} is satisfied.

By Theorem \ref{thm:main}, $D$ and $\GO$ are confocal ellipsoids.
\qed

\begin{remark}
In the course of the proof we showed that $A_j$ defined by \eqref{eq:fields} is zero, or equivalently, $\nabla u_j=(\Gg\Gb_j/\Ga)e_j$ in $D$. This uniformity of the electric field in the core is closely related to the equality conditions for the Hashin--Shtrikman trace bounds on the effective conductivity of periodic composites (see \cite{Grabovsky,Liu2010}).
\end{remark}

\section*{Declaration of competing interests}
The authors declare that they have no known competing financial interests or personal relationships that could have appeared to influence the work reported in this paper.

\section*{Declaration of generative AI use}
The authors interacted with ChatGPT while developing the proofs and writing the paper. The authors reviewed the output and take full responsibility for the accuracy and integrity of the paper.

\end{document}